\documentclass[12pt]{amsart}
\usepackage{mathpazo}
\usepackage{avant}
\usepackage{tensor}
\usepackage{graphicx}
\usepackage{amssymb}
\usepackage[backend=biber,style=alphabetic]{biblatex}

\newtheorem{thm}{Theorem}[section]
\newtheorem{cor}[thm]{Corollary}
\newtheorem{theorem}{Theorem}[section]

\newtheorem{lem}[thm]{Lemma}
\newtheorem{prop}[thm]{Proposition}
\theoremstyle{definition}

\theoremstyle{remark}
\newtheorem{rem}[thm]{Remark}

\numberwithin{equation}{section}

\newcommand{\R}{{\mathbb R}}
\newcommand{\N}{{\mathbb N}}
\newcommand{\E}{{\mathcal E}}
\newcommand{\OO}{{\mathcal O}}
\newcommand{\supp}{\operatorname{supp}}
\newcommand{\Tor}{\operatorname{Tor}}

\newcommand{\dist}{\operatorname{dist}}

\begin{document}

\title[Nonflatness of smooth submersions]{Nonflatness of smooth submersions in target dimension at
least three}

\author{Qingyun Zeng}
\address{Department of Mathematics,
  University of Pennsylvania, Philadelphia, PA 19104}
\email{qze@math.upenn.edu}

\date{November 30, 2026}

\begin{abstract}
Let \(p:X^{m+r}\to Y^m\) be a smooth submersion with nonempty source,
\(m\geq3\), and \(r\geq1\).  Pullback on ordinary rings of smooth
functions is nonflat, both globally and on germs at every source point.
This includes bundles over compact bases.  We construct a four-generated
ideal \(I\subset C^\infty(Y)\) for which
\[
\Tor_1^{C^\infty(Y)}
 \bigl(C^\infty(Y)/I,C^\infty(X)\bigr)\neq0.
\]
The Euclidean construction starts with families of polynomial syzygies
that require arbitrarily many generators. We place these families in
disjoint base balls and interpolate them in one fiber variable to form
a single smooth relation. The resulting ideal
in \(C^\infty(\R^3)\) is closed and satisfies compactwise
{\L}ojasiewicz inequalities. By encoding global relations in one
infinitely flat germ, we show that a Euclidean projection is flat
globally if and only if it is flat on germs. For a fixed target
dimension, the answer is the same for every finite positive fiber
dimension.

Parameterized flat division gives tensor injectivity for principal
ideals in every finite base dimension. For projection germs, the
quotient by the extended base-flat ideal is faithfully flat over the
formal base ring. On one product neighborhood we can remove the
formal base jets of an exact joint relation, leaving a jointly
base-flat remainder.
\end{abstract}

\maketitle

\tableofcontents

\section{Introduction}

Does a smooth submersion induce a flat homomorphism of ordinary
smooth-function rings? For a nonempty source, a target of dimension
at least three, and fibers of positive dimension, the answer is no.
A four-generated ideal witnesses the failure.

This higher-dimensional witness is distinct from the planar
counterexample in \cite{ZengPlanar2026}, which uses two generators.
The original four-generated Euclidean witness ideal is closed and
satisfies compactwise {\L}ojasiewicz inequalities; we assert these
properties only for that ideal, not for every witness transported to a
manifold.

Throughout, manifolds are Hausdorff, second countable, and without
boundary.  Let \(p:X\to Y\) be a smooth map.  Pullback defines a homomorphism
\[
p^*:C^\infty(Y)\longrightarrow C^\infty(X)
\]
and hence makes \(C^\infty(X)\) a module over \(C^\infty(Y)\).
For Euclidean projections, we prove that global and stalkwise flatness
are equivalent.  We work with ordinary algebraic tensor products;
Section~\ref{sec:dga-applications} compares this setting with intrinsic
\(C^\infty\)-ring coproducts and completed tensor products.

Steffens recorded the projection question as open in 2023
\cite[Proposition~4.0.2 and pp.~153--154]{Steffens2023} and related it
to conditions in derived \(C^\infty\)-geometry. Earlier discussions
treated one-dimensional cases and the equational criterion
\cite{MO1217,MO348380}.

Our four-generator construction answers this problem negatively in the
following range.

\begin{theorem}\label{thm:main}
Let \(m\geq3\) and \(r\geq1\), and let
\[
\pi_{m,r}:\R^{m+r}\longrightarrow\R^m
\]
be the coordinate projection.  Then the homomorphism
\[
\pi_{m,r}^*:C^\infty(\R^m)\longrightarrow C^\infty(\R^{m+r})
\]
is not flat as a homomorphism of ordinary commutative rings.  More
precisely, there is a four-generated ideal
\(I_m\subset C^\infty(\R^m)\) such that
\[
\Tor_1^{C^\infty(\R^m)}
\bigl(C^\infty(\R^m)/I_m,C^\infty(\R^{m+r})\bigr)\neq0.
\]
\end{theorem}

The failure is not confined to global coordinate projections.
The compression theorem below shows
\[
C^\infty(\R^{d+1})\text{ flat over }C^\infty(\R^d)
\quad\Longleftrightarrow\quad
\E_{d+1}\text{ flat over }\E_d,
\]
where \(\E_k\) is the real smooth-germ ring at the origin.
Consequently every nonempty submersion with target dimension at least
three and positive-dimensional fibers is nonflat, both on ordinary
global smooth-function rings and at every source-point stalk
(Corollary~\ref{cor:submersion-nonflat}).  The corollary covers
nonsurjective submersions and bundles over compact bases.  The associated
morphism of ordinary affine spectra is therefore nonflat as well.

The construction starts with the Artinian complete intersection
\[
S_N=\R[x,y,z]/(x^N,y^N,z^N).
\]
Multiplication by \(L^N\), where \(L=x+y+z\), has an \(N\)-dimensional
kernel in degree \(N-1\).  A basis of this kernel yields \(N\) syzygies
of the fixed four-entry row
\[
(x^N,y^N,z^N,L^N).
\]
A finite-jet argument on the fourth component shows that every
submodule of smooth-germ syzygies containing this family needs at
least \(N\) generators.  We place these local models in disjoint balls
centered at points \(p_N\to\infty\).  The resulting global row has a
countable family of syzygies that is not contained in any finitely
generated syzygy submodule.  Disjoint bumps in one fiber variable then
combine that family into one four-term relation, which represents the
required nonzero Tor class.

This initial construction is global and noncompact.  Positive smooth
damping and disjoint shrinking copies then encode its entire row and
relation into one infinitely flat germ; extraction would turn any finite
germ factorization into a forbidden global factorization.  The submersion
theorem and compatible cutoffs give the general manifold statement.
Appendix~\ref{app:loj} shows that the four-generated ideal in the
construction is closed and {\L}ojasiewicz in the compactwise sense of
Steffens; it is therefore a closed ideal for which algebraic tensor
injectivity fails.

The remaining results study parameterized division and formal relations;
they do not assert ordinary flatness of one-dimensional projections.
The first is a common-divisor theorem for an entire finite-dimensional
parameter space (Proposition~\ref{prop:closed-set-division}).

\begin{theorem}[Parameterized flat division]\label{thm:intro-flat-division}
Let \(C\subset\R\) be closed, let \(r\) be a nonnegative integer, and
let \(V\) be a finite-dimensional real vector space.  If
\(F\in C^\infty(\R\times\R^r;V)\) is flat along \(C\times\R^r\), then
there exist a nonnegative \(\rho\in C^\infty(\R)\), flat on \(C\) with
zero set \(C\), and \(G\in C^\infty(\R\times\R^r;V)\), flat along
\(C\times\R^r\), such that
\[
F(x,z)=\rho(x)G(x,z).
\]
\end{theorem}

The regularized-distance extension of this theorem to higher-dimensional
bases gives tensor injectivity for every principal ideal.  Passing to the
quotient by the extended base-flat ideal yields a faithfully flat algebra
over the formal base ring.  Formal lifting then removes the base jets of
every exact joint relation through finitely many exact base syzygies.
In base dimension two, the actual Taylor image of the smooth syzygy
module is free, and its rank is bounded by the row length.  These results
isolate the remaining finite-factorization problem for jointly
base-flat relations.

Sections~\ref{sec:algebraic-criterion}--\ref{sec:fiber-interpolation}
construct the nonzero Tor class and prove Theorem~\ref{thm:main}.
Section~\ref{sec:consequences} establishes fiber-dimension independence,
global--germ equivalence, and the manifold consequences.
Section~\ref{sec:flat-division} proves parameterized flat division and
principal-ideal injectivity.
Section~\ref{sec:dga-applications} compares ordinary, completed, and
intrinsic tensor products and discusses scalar extension for geometric
dgas.  Section~\ref{sec:formal-residual} develops the uniform formal
quotient and exact formal removal, ending with the low-dimensional
projection question.  Appendix~\ref{app:loj} proves that the
four-generated Euclidean witness ideal is closed and {\L}ojasiewicz.

\section{The algebraic flatness criterion}\label{sec:algebraic-criterion}

Tensor products are algebraic unless a completion is explicitly
indicated.  Let \(R\) be a commutative ring, let
\[
a=(a_1,\ldots,a_q)\in R^q,
\]
and let \(M\) be an \(R\)-module.  Write
\[
K_R(a)=
\left\{c=(c_1,\ldots,c_q)\in R^q:
  \sum_{i=1}^q a_ic_i=0\right\}
\]
and
\[
K_M(a)=
\left\{b=(b_1,\ldots,b_q)\in M^q:
  \sum_{i=1}^q a_ib_i=0\right\}.
\]
Let \(K_R(a)M\subset M^q\) denote the image of the natural map
\[
K_R(a)\otimes_RM\longrightarrow M^q.
\]
Thus \(K_R(a)M\) consists of finite sums of products of elements
of \(M\) with syzygy columns over \(R\).

The equational criterion for flatness states that \(M\) is flat over \(R\)
if and only if
\begin{equation}
K_M(a)=K_R(a)M
\label{eq:equational}
\end{equation}
for every finite row \(a\); see
\cite[Tag~00HK]{StacksProject}. If the equality fails for one row,
the following lemma gives an explicit nonzero tensor.

\begin{lem}\label{lem:tensor-witness}
Let \(I=(a_1,\ldots,a_q)\subset R\), and let
\(b=(b_1,\ldots,b_q)\in K_M(a)\).  If
\[
b\notin K_R(a)M,
\]
then
\[
\xi_b=\sum_{i=1}^q a_i\otimes b_i
\]
is a nonzero element of
\[
\ker\bigl(I\otimes_RM\longrightarrow M\bigr).
\]
Consequently,
\[
0\neq\xi_b\in\Tor_1^R(R/I,M).
\]
\end{lem}

\begin{proof}
Tensoring the exact sequence
\[
K_R(a)\longrightarrow R^q\longrightarrow I\longrightarrow0
\]
with \(M\) gives, by right exactness, the exact sequence
\begin{equation}
K_R(a)\otimes_RM\longrightarrow M^q
\longrightarrow I\otimes_RM\longrightarrow0.
\label{eq:tensor-presentation}
\end{equation}
The second arrow sends \(b\) to \(\xi_b\).  By exactness,
\(\xi_b=0\) if and only if \(b\in K_R(a)M\), so \(\xi_b\neq0\).
The multiplication map sends \(\xi_b\) to \(\sum_i a_ib_i=0\).

Finally, tensor the exact sequence
\[
0\longrightarrow I\longrightarrow R\longrightarrow R/I\longrightarrow0
\]
with \(M\).  Since \(\Tor_1^R(R,M)=0\), the resulting long exact Tor
sequence identifies
\[
\ker(I\otimes_RM\to M)
\cong\Tor_1^R(R/I,M).
\qedhere
\]
\end{proof}

\section{Lefschetz syzygies}\label{sec:lefschetz}

Fix \(N\geq2\), and set
\[
S_N=\R[x,y,z]/(x^N,y^N,z^N),
\qquad L=x+y+z.
\]
The algebra \(S_N\) is graded by total degree, with socle (top) degree
\[
s=3(N-1).
\]

\begin{lem}\label{lem:lefschetz}
For \(k\geq0\), multiplication by \(L^k\),
\[
L^k:(S_N)_d\longrightarrow(S_N)_{d+k},
\]
is injective when \(2d+k\leq s\) and surjective when
\(2d+k\geq s\).
\end{lem}

\begin{proof}
Let \(V_N=\R[t]/(t^N)\), with basis
\[
e_i=\frac{t^i}{i!},
\qquad 0\leq i<N.
\]
Define
\[
Ee_i=(i+1)e_{i+1},\qquad
Fe_i=(N-i)e_{i-1},\qquad
He_i=(2i-(N-1))e_i,
\]
where basis vectors with indices outside the displayed range are understood
to be zero.  A direct calculation gives
\[
[H,E]=2E,\qquad [H,F]=-2F,\qquad [E,F]=H.
\]
Thus \(V_N\) is the irreducible \(\mathfrak{sl}_2\)-module of highest
weight \(N-1\): the weight spaces are lines and the raising and lowering
operators connect adjacent lines. In this basis \(E\) is multiplication
by \(t\).

Under the isomorphism
\[
S_N\cong V_N^{\otimes3},
\]
multiplication by \(L\) becomes the sum of the raising operators on the
three factors:
\[
E_{\mathrm{tot}}=
E\otimes1\otimes1+
1\otimes E\otimes1+
1\otimes1\otimes E.
\]
The weights of the three factors add, so the total Cartan operator has weight
\[
w_d=2d-s
\]
on \((S_N)_d\).

Finite-dimensional \(\mathfrak{sl}_2\)-modules in characteristic zero are
completely reducible \cite[\S\S~6--7]{Humphreys1972}.  Complexification
preserves and reflects injectivity and surjectivity of real linear maps, so
it suffices to argue over \(\mathbb C\), one irreducible summand at a
time. On a summand of highest weight \(h\), the weights
\[
-h,-h+2,\ldots,h
\]
each have multiplicity one. A power of the raising operator maps a
weight line isomorphically onto its target whenever that target weight
occurs in the summand.

Suppose first that \(2d+k\leq s\), or equivalently
\(w_d+k\leq0\).  If the source weight \(w_d\) occurs in a summand, then
\(h\geq-w_d\); together with the case hypothesis, this gives
\[
w_d+2k\leq-w_d\leq h.
\]
Thus the target weight occurs. The map \(E_{\mathrm{tot}}^k\) is
injective on the source weight line in every such summand, and hence
on the full source weight space.

If \(2d+k\geq s\), then \(w_d+k\geq0\).  Whenever the target weight
\(w_d+2k\) occurs in a summand, one has \(h\geq w_d+2k\); together with
the case hypothesis, this gives
\[
w_d\geq-(w_d+2k)\geq-h.
\]
The source weight therefore occurs in that summand, and its line maps onto
the target weight line. This proves surjectivity on the full target weight space.
\end{proof}

\begin{cor}\label{cor:kernel-dimension}
Multiplication by \(L^N\) is injective on \((S_N)_d\) for
\(d\leq N-2\), and
\[
L^N:(S_N)_{N-1}\longrightarrow(S_N)_{2N-1}
\]
is surjective with \(N\)-dimensional kernel.
\end{cor}

\begin{proof}
For \(d\leq N-2\),
\[
2d+N\leq3N-4<3N-3=s.
\]
For \(d=N-1\),
\[
2(N-1)+N=3N-2>s,
\]
so Lemma~\ref{lem:lefschetz} gives injectivity in the first case and
surjectivity in the second.

Every monomial of degree \(N-1\) has each exponent below \(N\).
All such monomials survive in the quotient, so
\[
\dim(S_N)_{N-1}=\binom{N+1}{2}.
\]
Complementing exponents in the top monomial gives a bijection of
monomial bases, so \(\dim(S_N)_d=\dim(S_N)_{s-d}\). Hence
\[
\dim(S_N)_{2N-1}
=\dim(S_N)_{N-2}
=\binom N2.
\]
By surjectivity, the kernel dimension is the difference of these two
dimensions, namely \(N\).
\end{proof}

Let
\[
G_N=
\ker\bigl(L^N:(S_N)_{N-1}\to(S_N)_{2N-1}\bigr),
\]
and represent a basis by the homogeneous polynomials
\[
g_{N,1},\ldots,g_{N,N}\in\R[x,y,z]_{N-1}.
\]
Since \(L^Ng_{N,j}\) vanishes in \(S_N\),
\[
L^Ng_{N,j}\in(x^N,y^N,z^N).
\]
Taking the homogeneous component of degree \(2N-1\) gives polynomials
\(u_{N,j,\ell}\), homogeneous of degree \(N-1\), such that
\begin{equation}
L^Ng_{N,j}
=x^Nu_{N,j,1}+y^Nu_{N,j,2}+z^Nu_{N,j,3}.
\label{eq:polynomial-division}
\end{equation}
Equivalently,
\begin{equation}
\kappa_{N,j}=
\bigl(-u_{N,j,1},-u_{N,j,2},-u_{N,j,3},g_{N,j}\bigr)
\label{eq:kappa}
\end{equation}
is a syzygy of the row
\begin{equation}
a^{(N)}=(x^N,y^N,z^N,L^N).
\label{eq:local-row}
\end{equation}

\section{The smooth-germ obstruction}\label{sec:germ-obstruction}

Let \(\E_3=C^\infty_0(\R^3)\) be the ring of smooth germs at the origin,
and write
\[
K_N=K_{\E_3}(a^{(N)}).
\]
For \(c=(c_1,c_2,c_3,h)\in K_N\), taking Taylor series componentwise and
reducing the resulting relation modulo \((x^N,y^N,z^N)\) gives
\begin{equation}
L^NT(h)=0\qquad\text{in }S_N.
\label{eq:taylor-relation}
\end{equation}
This relation holds degree by degree, and reduction modulo
\((x^N,y^N,z^N)\) preserves every homogeneous term of total degree below
\(N\).  Hence Corollary~\ref{cor:kernel-dimension}, applied in each such
degree, shows that \(h\) has no nonzero Taylor term of degree below
\(N-1\), and that its degree-\((N-1)\) term belongs to \(G_N\).

Define
\[
\lambda_N:K_N\longrightarrow G_N
\]
by taking the degree-\((N-1)\) Taylor term of the fourth component.  If
\(f\in\E_3\), then
\begin{equation}
\lambda_N(fc)=f(0)\lambda_N(c),
\label{eq:lambda-scalar}
\end{equation}
because the fourth component of \(c\) has no nonzero Taylor term of lower
degree. Thus \(\lambda_N\) is \(\E_3\)-linear when germs act on
\(G_N\) by evaluation at the origin.
Moreover,
\begin{equation}
\lambda_N(\kappa_{N,j})=g_{N,j}.
\label{eq:lambda-kappa}
\end{equation}

\begin{prop}\label{prop:local-lower-bound}
Suppose that \(c^{(1)},\ldots,c^{(q)}\in K_N\) generate a submodule
containing
\[
\kappa_{N,1},\ldots,\kappa_{N,N}.
\]
Then \(q\geq N\).
\end{prop}

\begin{proof}
Write
\[
\kappa_{N,j}=\sum_{\ell=1}^q f_{j\ell}c^{(\ell)}
\qquad(f_{j\ell}\in\E_3).
\]
Applying \(\lambda_N\) and using \eqref{eq:lambda-scalar} gives
\[
g_{N,j}=
\sum_{\ell=1}^q
f_{j\ell}(0)\lambda_N(c^{(\ell)}).
\]
The \(N\) vectors \(g_{N,1},\ldots,g_{N,N}\) are linearly independent
in \(G_N\), so they cannot lie in the span of fewer than \(N\) vectors.
\end{proof}

\begin{rem}
The map \(\lambda_N\) depends only on a finite jet of the fourth
component. It therefore vanishes on relations whose fourth component
is flat at the origin. Since coefficients act on this jet by their
values at the origin, the finite-dimensional space \(G_N\) detects the
lower bound without any finite-generation assumption on \(K_N\).
\end{rem}

\section{A global row with unbounded local complexity}\label{sec:global-row}

Put
\[
p_N=(10N,0,0)\in\R^3,\qquad N\geq2,
\]
and define translated coordinates and their sum by
\[
X_N=x_1-10N,\qquad
Y_N=x_2,\qquad
Z_N=x_3,\qquad
L_N=X_N+Y_N+Z_N.
\]
Fix smooth functions \(0\leq\eta_N,\theta_N\leq1\) satisfying
\begin{equation}
\eta_N=1\ \text{on }B(p_N,2),
\qquad
\supp\eta_N\subset B(p_N,3),
\label{eq:eta-support}
\end{equation}
and
\begin{equation}
\theta_N=1\ \text{on }B(p_N,\tfrac12),
\qquad
\supp\theta_N\subset B(p_N,1).
\label{eq:theta-support}
\end{equation}
The supports of the \(\eta_N\) are pairwise disjoint.

Define a global row \(a=(a_1,a_2,a_3,a_4)\in C^\infty(\R^3)^4\) by
\begin{equation}
a_1=1+\sum_{N\geq2}\eta_N(X_N^N-1),
\label{eq:a1}
\end{equation}
\begin{equation}
a_2=\sum_{N\geq2}\eta_NY_N^N,\qquad
a_3=\sum_{N\geq2}\eta_NZ_N^N,\qquad
a_4=\sum_{N\geq2}\eta_NL_N^N.
\label{eq:a234}
\end{equation}
These sums are locally finite and therefore define smooth functions.  By
disjointness, on \(B(p_N,2)\) the row is exactly
\begin{equation}
a=(X_N^N,Y_N^N,Z_N^N,L_N^N).
\label{eq:row-near-pn}
\end{equation}

Translate the polynomials in \eqref{eq:kappa} to the coordinates
\((X_N,Y_N,Z_N)\), and set
\begin{equation}
k_{N,j}=\theta_N
\bigl(
-u_{N,j,1},-u_{N,j,2},-u_{N,j,3},g_{N,j}
\bigr),
\label{eq:global-syzygies}
\end{equation}
which vanishes off \(\supp\theta_N\). On that support \(\eta_N=1\),
so the row agrees with the translated polynomial row. Multiplying
\eqref{eq:polynomial-division} by the cutoff therefore gives the
global relation
\begin{equation}
\sum_{i=1}^4a_i k_{N,j,i}=0.
\label{eq:global-syzygy-relation}
\end{equation}
Thus
\[
k_{N,j}\in K_{C^\infty(\R^3)}(a).
\]
Since \(\theta_N=1\) near \(p_N\), the germ of \(k_{N,j}\) at \(p_N\) is the
translated germ of \(\kappa_{N,j}\).

\begin{prop}\label{prop:no-finite-envelope}
The family
\[
\mathcal K=
\{k_{N,j}:N\geq2,\ 1\leq j\leq N\}
\]
is not contained in any finitely generated submodule of
\(K_{C^\infty(\R^3)}(a)\).
\end{prop}

\begin{proof}
Suppose that \(\mathcal K\) were contained in the submodule generated by
\[
c^{(1)},\ldots,c^{(q)}
\in K_{C^\infty(\R^3)}(a).
\]
The row and the family were fixed before this list was chosen. Take
\(N>q\) and pass to germs at \(p_N\). The germs of all \(N\) syzygies
\[
k_{N,1},\ldots,k_{N,N}
\]
would then lie in the submodule generated by the \(q\) germs
\[
c^{(1)}_{p_N},\ldots,c^{(q)}_{p_N}.
\]
Translating the proposed generators back to the origin gives syzygies
of the polynomial row, contrary to Proposition~\ref{prop:local-lower-bound}.
\end{proof}

\begin{rem}
Every compact subset of \(\R^3\) meets only finitely many of the supports
used above, so the constructed functions are smooth; each \(k_{N,j}\) is
compactly supported. By contrast, the algebraic span on the right of
\eqref{eq:equational} consists of finite sums.
\end{rem}

\section{Fiber interpolation and the Tor class}\label{sec:fiber-interpolation}

For the basic projection, put
\[
A=C^\infty(\R^3),\qquad
P=C^\infty(\R^3\times\R).
\]
Choose a bijection
\[
\nu:\{(N,j):N\geq2,\ 1\leq j\leq N\}\longrightarrow\N,
\]
and choose
\[
\chi\in C_c^\infty((-1/3,1/3)),
\qquad \chi(0)=1.
\]
Set
\[
\chi_{N,j}(t)=\chi(t-\nu(N,j)).
\]
The bumps have pairwise disjoint supports because their centers
are distinct integers. For
\(i=1,\ldots,4\), define
\begin{equation}
b_i(x,t)=
\sum_{N\geq2}\sum_{j=1}^N
\chi_{N,j}(t)k_{N,j,i}(x).
\label{eq:b-definition}
\end{equation}
The sum is locally finite in \(t\), so each \(b_i\) is jointly smooth.
At each bump center the interpolant recovers the corresponding
base syzygy, since the bump has value one there.
Equation~\eqref{eq:global-syzygy-relation} gives the four-term relation
\begin{equation}
\sum_{i=1}^4a_i(x)b_i(x,t)=0.
\label{eq:four-term-relation}
\end{equation}

\begin{prop}\label{prop:relation-not-induced}
The relation \(b=(b_1,b_2,b_3,b_4)\) does not belong to
\[
K_A(a)P\subset P^4.
\]
\end{prop}

\begin{proof}
Suppose that there were a finite factorization
\begin{equation}
b=\sum_{\ell=1}^q c^{(\ell)}H_\ell,
\qquad
c^{(\ell)}\in K_A(a),\quad H_\ell\in P.
\label{eq:hypothetical-factorization}
\end{equation}
Evaluating the coefficients at \(t=\nu(N,j)\) leaves the base
syzygies unchanged and gives
\begin{equation}
k_{N,j}
=\sum_{\ell=1}^q
c^{(\ell)}H_\ell(\mathord\cdot,\nu(N,j)).
\label{eq:evaluated-factorization}
\end{equation}
Every member of \(\mathcal K\) would therefore lie in the submodule
generated by the same list \(c^{(1)},\ldots,c^{(q)}\), contrary
to Proposition~\ref{prop:no-finite-envelope}.
\end{proof}

Let
\[
I=(a_1,a_2,a_3,a_4)\subset A.
\]
Apply Lemma~\ref{lem:tensor-witness} to the relation in
Proposition~\ref{prop:relation-not-induced}. By
\eqref{eq:four-term-relation}, the nonzero tensor
\begin{equation}
\xi=\sum_{i=1}^4a_i\otimes b_i
\in I\otimes_AP
\label{eq:xi}
\end{equation}
has zero multiplication image:
\[
\xi\longmapsto0
\quad\text{under}\quad
I\otimes_AP\longrightarrow P.
\]
The kernel identification in the lemma therefore gives
\begin{equation}
0\neq\xi\in\Tor_1^A(A/I,P),
\label{eq:tor-nonzero}
\end{equation}
and \(P\) is not flat over \(A\).

To obtain the higher-dimensional obstruction, extend the relation
constantly in the extra coordinates and recover it by setting them to zero.

\begin{prop}\label{prop:higher-dimensions}
For every \(m\geq3\) and \(r\geq1\),
\[
C^\infty(\R^{m+r})
\]
is not flat over \(C^\infty(\R^m)\) via coordinate projection.
\end{prop}

\begin{proof}
Write base coordinates as \(x=(x_1,\ldots,x_m)\) and fiber coordinates
as \(z=(z_1,\ldots,z_r)\).  Define
\[
\widetilde a_i(x)=a_i(x_1,x_2,x_3),
\qquad
\widetilde b_i(x,z)=b_i(x_1,x_2,x_3,z_1).
\]
Then \(\sum_i\widetilde a_i\widetilde b_i=0\).

Suppose finitely many base syzygies over \(C^\infty(\R^m)\) factor
this relation. Restrict the factorization to
\[
x_4=\cdots=x_m=0,\qquad
z_2=\cdots=z_r=0.
\]
The restricted base columns are syzygies of \(a\), and the
restricted identity would factor \(b\) through finitely many elements of
\(K_A(a)\).  This contradicts
Proposition~\ref{prop:relation-not-induced}. Applying
Lemma~\ref{lem:tensor-witness} to the extended row gives the
asserted nonzero Tor class.
\end{proof}

Proposition~\ref{prop:higher-dimensions} proves
Theorem~\ref{thm:main}.

\section{Consequences}\label{sec:consequences}

\subsection{Faithfulness without flatness}

For \(m\geq3\) and \(r\geq1\), the projection
\(\R^{m+r}\to\R^m\) is surjective.  Evaluation at a fixed
fiber point is a \(C^\infty(\R^m)\)-linear retraction
\[
C^\infty(\R^{m+r})\longrightarrow C^\infty(\R^m)
\]
of pullback. Tensoring this retraction with any module splits the unit
\[
M\longrightarrow
M\otimes_{C^\infty(\R^m)}C^\infty(\R^{m+r})
\]
for every \(M\). Thus scalar extension is faithful, but by
Theorem~\ref{thm:main} it is not exact.

\subsection{A fiber-evaluation map}

Majer proposed the following evaluation map in a discussion of
projection flatness \cite{Majer2019}.
As in Section~\ref{sec:fiber-interpolation}, put \(A=C^\infty(\R^3)\) and
\(P=C^\infty(\R^3\times\R)\).  For an \(A\)-module \(M\), consider the natural map
\begin{equation}
\Phi_M:M\otimes_AP\longrightarrow M^\R,
\qquad
\Phi_M(m\otimes f)(t)=f(\mathord\cdot,t)m,
\label{eq:phi}
\end{equation}
where \(M^\R\) denotes the \(A\)-module of all functions \(\R\to M\).
The pairing is balanced over \(A\), so it defines a map on the tensor product. The class
\(\xi\) from \eqref{eq:xi} satisfies
\[
\Phi_I(\xi)(t)=
\sum_{i=1}^4b_i(\mathord\cdot,t)a_i=0
\]
for every \(t\), although \(\xi\neq0\).  Thus \(\Phi_M\) need not be
injective, even for a four-generated ideal \(M=I\).

\subsection{Independence of the fiber dimension}

\begin{prop}\label{prop:fiber-dimension-retract}
Put \(A_d=C^\infty(\R^d)\) and
\(P_{d,r}=C^\infty(\R^d\times\R^r)\).  For every finite \(d\geq0\)
and \(r\geq1\), there are \(A_d\)-linear maps
\[
\iota_r:P_{d,r}\longrightarrow P_{d,1},
\qquad
\rho_r:P_{d,1}\longrightarrow P_{d,r},
\qquad
\rho_r\iota_r=1.
\]
There is also an \(A_d\)-module retraction in the opposite direction.
Consequently, ordinary flatness of \(P_{d,r}\) over \(A_d\) is independent
of the finite positive fiber dimension.  Finite relation factorizations
transfer without increasing the number of base syzygies.
\end{prop}

\begin{proof}
The maps in this proof act only on the fiber variables, leaving
\(x\in\R^d\) as a smooth parameter. Write
\(\mathbb T_4=\R/4\mathbb Z\).

First, real Fourier reindexing gives an \(A_d\)-linear isomorphism
\[
J_r:C^\infty(\R^d\times\mathbb T_4^r)
\longrightarrow C^\infty(\R^d\times\mathbb T_4).
\]
To track regularity in the base, use the real basis
\[
1,\qquad \sqrt2\cos(\pi nt/2),\qquad
\sqrt2\sin(\pi nt/2),\qquad n\geq1.
\]
Enumerate its tensor products in nondecreasing maximum frequency,
starting at index \(j=0\) with the constant.
There are \((2M+1)^r\) basis elements of maximum frequency at most \(M\);
hence \(1+j\asymp_r(1+M)^r\). Send the \(j\)-th coefficient to the
\(j\)-th place in the one-variable real basis.
Integration by parts with powers of \(1-\Delta_t\) characterizes joint
smoothness by
\[
\sup_{j,\;x\in K}(1+j)^L
 \bigl|\partial_x^\alpha c_j(x)\bigr|<\infty
\]
for every compact \(K\subset\R^d\), multi-index \(\alpha\), and integer
\(L\). The two frequency enumerations are polynomially comparable,
so reindexing preserves the bounds in both directions. Conversely, for
each mixed derivative, choose \(L\) at least two greater than its
frequency power. The derivative series then converges absolutely and
uniformly on compact sets.
Thus reindexing and its inverse preserve joint smoothness and commute
with multiplication by base functions.

Next choose
\[
\varphi\in C_c^\infty((-1,1)^r),\qquad
\sum_{k\in\mathbb Z^r}\varphi(y-k)=1,
\]
and choose
\(\eta\in C_c^\infty((-3/2,3/2)^r)\) equal to one on
\(\supp\varphi\).  Such a \(\varphi\) is obtained by normalizing a
nonnegative bump positive on \([-1/2,1/2]^r\) by the sum of its integer
translates.  Define
\[
\begin{split}
(EB)_k(x,[t])
 &=\sum_{\ell\in\mathbb Z^r}
   \varphi(t+4\ell)B(x,k+t+4\ell),\\
R(f)(x,y)
 &=\sum_{k\in\mathbb Z^r}\eta(y-k)f_k(x,[y-k]).
\end{split}
\]
These maps make \(P_{d,r}\) a retract of the full product
\(\prod_{k\in\mathbb Z^r}C^\infty(\R^d\times\mathbb T_4^r)\).
Indeed, on \(\supp\eta(y-k)\), if \(\ell\) is nonzero then some
coordinate of \(y-k+4\ell\) has modulus greater than \(5/2>1\).
Thus only \(\ell=0\) contributes to \(RE\), and
\[
RE B=\sum_k\eta(y-k)\varphi(y-k)B=B.
\]
The sums are locally finite in the fiber variables, so the construction
requires no bound in the tile index.

Apply \(J_r\) in each product coordinate and enumerate the tiles by
\(i=1,2,\ldots\).  Choose
\(\omega\in C_c^\infty((-5/2,5/2))\) with
\(\sum_{\ell\in\mathbb Z}\omega(s+4\ell)=1\), and choose
\(\psi\in C_c^\infty((-3,3))\) equal to one on \(\supp\omega\).
Normalizing a nonnegative bump positive on \([-2,2]\) gives such an
\(\omega\).  Set
\[
\begin{split}
S(g)(x,t)
 &=\sum_{i\geq1}\psi(t-8i)g_i(x,[t-8i]),\\
(TG)_i(x,[s])
 &=\sum_{\ell\in\mathbb Z}
   \omega(s+4\ell)G(x,8i+s+4\ell).
\end{split}
\]
The blocks of \(S\) are disjoint and escape to infinity.
The map \(T_i\) samples only the part of the \(i\)-th block where
its cutoff is one. Periodicity and the identity for \(\omega\) give \(TS=1\) on the
full product.  Thus, writing \(\mathbf J_r\) for coordinatewise
reindexing,
\[
\iota_r=S\mathbf J_rE,\qquad
\rho_r=R\mathbf J_r^{-1}T
\]
satisfy \(\rho_r\iota_r=RE=1\).  Every constituent map is \(A_d\)-linear.

For the reverse retraction, extend constantly in the last \(r-1\) fiber
coordinates and then evaluate them at zero. The flatness equivalence
follows because a direct summand of a flat module is flat. Finally, if
\(\iota_rB=\sum_{j=1}^Nc_jH_j\) is a finite relation factorization,
then \(B=\sum_{j=1}^Nc_j\rho_r(H_j)\), with the same exact base syzygies.
The reverse transfer is identical.
\end{proof}

\subsection{A graph retraction for arbitrary submersions}

\begin{prop}\label{prop:submersion-graph-retract}
Let \(p:\R^n\to\R^m\) be a smooth submersion, \(n\geq m\geq1\).
Then \(C^\infty(\R^n)\), with its pullback module structure, is an
ordinary \(C^\infty(\R^m)\)-module direct summand of
\(C^\infty(\R^m\times\R^n)\).
\end{prop}

\begin{proof}
Restriction to the closed graph of \(p\) is the module map
\[
\mathcal R(F)(x)=F(p(x),x).
\]
The differential of \(p\) has a smooth right inverse
\[
H_x=dp_x^{\mathsf T}(dp_xdp_x^{\mathsf T})^{-1}.
\]
For fixed \((y,x)\), put \(\delta=y-p(x)\) and solve
\[
\dot\gamma(t)=H_{\gamma(t)}\delta,\qquad \gamma(0)=x.
\]
Let \(\Omega\) be the open set of pairs for which the solution exists
through \(t=1\).  It contains the graph, where \(\delta=0\).
Smooth dependence on parameters for ordinary differential equations makes
\(r(y,x)=\gamma(1)\) smooth on \(\Omega\).  Since
\[
\frac{d}{dt}p(\gamma(t))=\delta,
\]
we have \(p(r(y,x))=y\) and \(r(p(x),x)=x\).

Choose a smooth cutoff \(\chi\), equal to one on the graph, whose
closed support is contained in \(\Omega\).  Such a cutoff exists because
the graph is closed; it need not have compact support.  Define
\[
\mathcal E(b)(y,x)=\chi(y,x)b(r(y,x))
\]
on \(\Omega\), and zero outside.  The support condition makes this
extension smooth.  For \(a\in C^\infty(\R^m)\),
\[
\mathcal E((a\circ p)b)(y,x)
=a(y)\mathcal E(b)(y,x).
\]
Thus \(\mathcal E\) is a module map and
\(\mathcal R\mathcal E=1\), as required.
\end{proof}

\begin{cor}\label{cor:one-fiber-submersion-reduction}
For a fixed \(m\geq1\), the following are equivalent:
\begin{enumerate}
\item \(C^\infty(\R^{m+1})\) is flat over \(C^\infty(\R^m)\) via
  coordinate projection;
\item every submersion \(p:\R^n\to\R^m\), for every finite \(n\geq m\),
  induces a flat homomorphism of ordinary smooth-function rings.
\end{enumerate}
\end{cor}

\begin{proof}
Proposition~\ref{prop:fiber-dimension-retract} transfers (1) to the
projection module in Proposition~\ref{prop:submersion-graph-retract},
whose direct summand is therefore flat.  Conversely, (2) includes the
coordinate projection with \(n=m+1\).
\end{proof}

Flatness for projections in target dimension \(D\) implies flatness in
every \(d\leq D\): extend a \(d\)-dimensional row and relation
constantly in the extra base coordinates, factor in dimension
\(D\), and specialize those coordinates to zero.  Equivalently,
nonflatness in dimension \(d\) implies nonflatness in every larger target
dimension.  To pass from projections to arbitrary submersions, we next
transfer the obstruction to germs and use submersion coordinates.

\subsection{Compressing global relations into one germ}

\begin{lem}[Positive damping]\label{lem:positive-damping}
Let \(\Omega\subset\R^k\) be bounded and open, and let
\(F\in C^\infty(\Omega,\R^q)\).  There is
\(s\in C_c^\infty(\R^k)\), positive on \(\Omega\), such that both
\(s\) and the zero extension of \(sF\) are smooth and have every
derivative zero on \(\R^k\setminus\Omega\).
\end{lem}

\begin{proof}
For \(\Omega=\varnothing\), take \(s=0\).  Otherwise choose a
countable locally finite nonnegative smooth partition
\(\sum_{j\geq1}\theta_j=1\) on \(\Omega\), with
\(\supp\theta_j\Subset\Omega\).  The zero extensions of
\(\theta_j\) and \(\theta_jF\) are smooth and compactly supported.
Here \(\|\cdot\|_{C^j}\) denotes the maximum of the global suprema
of all component derivatives of orders at most \(j\).  Set
\[
\epsilon_j=
\frac{2^{-j}}
 {1+\|\theta_j\|_{C^j}+\|\theta_jF\|_{C^j}}>0,
\qquad
s=\sum_j\epsilon_j\theta_j,\quad
G=\sum_j\epsilon_j\theta_jF.
\]
At each fixed derivative order, the tail terms are bounded uniformly
by \(2^{-j}\). Thus both series converge uniformly with every
derivative on \(\R^k\). On \(\Omega\), local finiteness gives
\(G=sF\), and the partition identity gives \(s>0\). Outside \(\Omega\)
all derivatives vanish term by term, so those of \(s,G\) vanish there
as well, including on the boundary.
Their supports lie in the compact set \(\overline\Omega\).
\end{proof}

\begin{prop}[Compression and whole-copy extraction]
\label{prop:relation-compression}
Fix \(d,q\geq1\).  For every sequence of global relations
\[
a_n\in C^\infty(\R^d)^q,\qquad
B_n\in C^\infty(\R^d\times\R)^q,\qquad a_nB_n=0,
\]
there are global smooth vectors \(a_*,B_*\) with \(a_*B_*=0\)
such that \(a_*\) is flat at zero and \(B_*\) is jointly base-flat
along \(\{0\}\times\R\).  Any factorization of their germ relation
through \(N\) exact base germs yields global factorizations of
every sufficiently late \((a_n,B_n)\) through at most \(N\)
exact base columns.
\end{prop}

\begin{proof}
Let
\[
z_n=2^{-n}e_1,\qquad r_n=2^{-n-3},\qquad
D_n=B(z_n,r_n),\qquad J_n=(-r_n,r_n).
\]
The closed base balls are pairwise disjoint and avoid zero.
The closed products \(\overline D_n\times\overline J_n\) eventually
lie inside any given neighborhood of \((0,0)\).
Choose diffeomorphisms
\[
\phi_n(u)=z_n+\frac{r_nu}{\sqrt{1+|u|^2}},
\qquad
\psi_n(v)=\frac{r_nv}{\sqrt{1+v^2}}
\]
from \(\R^d,\R\) onto \(D_n,J_n\), respectively.  On these
open copies put
\[
f_n=a_n\circ\phi_n^{-1},\qquad
G_n=B_n\circ(\phi_n^{-1},\psi_n^{-1}).
\]
Lemma~\ref{lem:positive-damping}, applied separately to the row
and relation, gives positive scalars \(s_n\) on \(D_n\) and
\(t_n\) on \(D_n\times J_n\), with smooth compactly supported
zero extensions
\[
A_n=\operatorname{Ext}_0(s_nf_n),\qquad
C_n=\operatorname{Ext}_0(t_nG_n).
\]
Choose \(\lambda_n,\mu_n>0\) so that
\[
\|\lambda_nA_n\|_{C^n}\leq2^{-n},\qquad
\|\mu_nC_n\|_{C^n}\leq2^{-n},
\]
and define
\[
a_*=\sum_n\lambda_nA_n,\qquad
B_*=\sum_n\mu_nC_n.
\]
Both series converge uniformly with every derivative.  Each
summand has zero base jets along \(x=0\), so termwise
differentiation proves the asserted flatness, including all mixed
derivatives of \(B_*\).  Disjoint base supports show that at most
one index contributes at each point.  Its row and relation are
scalar multiples of an exact pair; hence \(a_*B_*=0\) everywhere.

Suppose a germ factorization is represented by
\[
B_*=\sum_{j=1}^N c_j(x)H_j(x,y),\qquad a_*c_j=0
\]
on a product \(U\times V\) about \((0,0)\).
A single product suffices because the list of functions and identities
is finite. For every sufficiently large \(n\), it contains the whole
of \(D_n\times J_n\). Put
\[
c_{n,j}=c_j\circ\phi_n,\qquad
H_{n,j}(u,v)=
\frac{H_j(\phi_n(u),\psi_n(v))}
 {\mu_nt_n(\phi_n(u),\psi_n(v))}.
\]
The functions are smooth on all of their Euclidean domains.
Cancellation of the positive scalar \(\lambda_ns_n\) on \(D_n\)
gives \(a_nc_{n,j}=0\).  Pulling back the factorization and
dividing by the positive relation scalar gives
\[
B_n=\sum_{j=1}^N c_{n,j}H_{n,j}.
\]
The reciprocals are smooth on the open copies. Growth at their
boundaries corresponds to growth at infinity in the original Euclidean
domains and does not affect the algebraic factorization. It has \(N\)
columns.
\end{proof}

\begin{thm}[Global and germ projection flatness]
\label{thm:global-germ-flatness}
For every \(d\geq1\),
\[
C^\infty(\R^d\times\R)\text{ is flat over }C^\infty(\R^d)
\quad\Longleftrightarrow\quad
\E_{d+1}\text{ is flat over }\E_d.
\]
The same equivalence holds for every finite positive fiber
dimension, and its truth is independent of that dimension.
If these conditions hold, then for each fixed row length \(q\)
there is a finite bound \(N(d,q)\) on the number of exact base
columns needed for every global \(q\)-entry relation, uniformly
over all finite positive fiber dimensions.
\end{thm}

\begin{proof}
Assume germ flatness.  Given one global finite relation \((a,B)\),
apply Proposition~\ref{prop:relation-compression} to the constant
sequence \((a_n,B_n)=(a,B)\). A finite factorization of the compressed
germ thus gives a finite global factorization of the original relation.
The equational criterion yields global flatness.

Conversely, represent a finite germ relation on a product
neighborhood.  Multiply its row by a compactly supported base
cutoff and its relation by a compactly supported product cutoff,
both equal to one near the relevant origin, and extend by zero.
Their product remains zero, and their germs are unchanged.
A global factorization therefore restricts to the required germ
factorization.

For more fiber variables, germ flatness implies one-fiber germ
flatness by extension and evaluation in the extra coordinates.
One-fiber global flatness implies global flatness for all finite
positive fiber dimensions by
Proposition~\ref{prop:fiber-dimension-retract}; the same cutoff
argument then gives their germ flatness.

Finally, if no uniform bound existed for a fixed \(q\) and one
fiber variable, we could choose a sequence whose relation at index
\(n\) admits no factorization through \(n\) columns.
A finite germ factorization of the compressed relation uses some
\(N\) columns. Extraction gives a contradiction for every
sufficiently large \(n>N\).
The fiber retractions preserve column counts, proving the
remaining assertion.
\end{proof}

The integer \(N(d,q)\) is uniform in the row and the relation, whereas
the base columns may depend on both.  Its existence follows from
compression of a sequence of relations into a single new row.

\begin{cor}[Positive-dimensional submersions]
\label{cor:submersion-nonflat}
Let \(p:X^{m+r}\to Y^m\) be a smooth submersion with nonempty
source, \(m\geq3\), and \(r\geq1\).  Assume the manifolds are
Hausdorff, second countable, and without boundary.  At every
\(x\in X\), the ordinary stalk map
\[
C^\infty_{p(x)}(Y)\longrightarrow C^\infty_x(X)
\]
is nonflat.  Moreover, there is a four-generated ideal
\(I\subset C^\infty(Y)\) with
\[
\Tor_1^{C^\infty(Y)}
\bigl(C^\infty(Y)/I,C^\infty(X)\bigr)\neq0.
\]
In particular the global pullback map is nonflat.
\end{cor}

\begin{proof}
Repeat the four-entry relation of Theorem~\ref{thm:main}, with
one fiber variable, in Proposition~\ref{prop:relation-compression}.
The compressed germ relation still has four entries. It has no
factorization through finitely many base germs, since extraction would
factor the original global relation. Adding fiber variables does not
remove the obstruction: setting those variables to zero would recover
a factorization in one fiber variable.

The submersion theorem identifies the stalk map at any source
point with \(\E_m\to\E_{m+r}\), proving the first assertion.
For the global assertion, choose one such point and represent its
nonfactorable row \(a\) on a target chart \(U\), and its relation
\(B\) on a source chart \(W\), with \(p(W)\subset U\).
Take a source cutoff \(\chi\in C_c^\infty(W)\), equal to one near
the point.  Choose a target cutoff \(\eta\in C_c^\infty(U)\),
equal to one near the compact set \(p(\supp\chi)\).
Extend \(\eta a\) and \(\chi B\) by zero to \(Y\) and \(X\).
They give an exact global four-entry relation.
Any finite global factorization would restrict to a forbidden
stalk factorization where both cutoffs are one.  Apply
Lemma~\ref{lem:tensor-witness} to the ideal generated by the
four global row entries.
\end{proof}

The corollary applies to nonsurjective submersions and bundles over
compact bases.  It also gives nonflatness of the ordinary sheaf map
\(p^{-1}C^\infty_Y\to C^\infty_X\), whose flatness is tested at stalks.
For comparison, a submersion with zero-dimensional fibers is a local
diffeomorphism and induces isomorphisms on smooth stalks.

\section{Parameterized flat division}
\label{sec:flat-division}

A finite family of jointly smooth functions flat along a closed subset
of the base admits a common scalar divisor, positive off the set and
flat on it.
The proof uses a denominator chosen simultaneously for countably many
decay estimates.

\begin{lem}[Slow denominator]\label{lem:slow-denominator}
Let \(A_1,A_2,\ldots:(0,1]\to[0,\infty)\) be arbitrary functions such that
\[
t^{-N}A_\nu(t)\longrightarrow0
\]
for every \(\nu\) and \(N\).  There is
\(r\in C^\infty([0,1])\) satisfying
\[
r(0)=0,\qquad r(t)>0\quad(0<t\leq1),
\]
and flat at zero, such that
\begin{equation}
t^{-N}\frac{A_\nu(t)}{r(t)^s}\longrightarrow0
\label{eq:slow-denominator}
\end{equation}
for every \(\nu,N\), and \(s\geq1\).
\end{lem}

\begin{proof}
Write \(t=e^{-u}\).  Choose \(T_k\to\infty\), with disjoint unit transition
intervals, so that
\[
A_\nu(e^{-u})\leq e^{-4k^2u}
\]
for \(\nu\leq k\) and \(u\geq T_k\).  A smoothed staircase
\(\lambda(u)\), equal to \(k\) on \([T_k,T_{k+1})\) up to a bounded
transition error, may be chosen with bounded positive-order derivatives.
Set
\[
r(e^{-u})=e^{-u\lambda(u)}.
\]
For fixed \(\nu,N,s\), on all but finitely many steps the quotient in
\eqref{eq:slow-denominator} is bounded by
\[
\exp\bigl((-4k^2+s(k+1)+N)u\bigr),
\]
which tends to zero.  Since \(\lambda(u)\to\infty\),
\(\lambda(u)=O(u)\), and its positive-order derivatives are bounded,
repeated use of \(\partial_t=-e^u\partial_u\) shows that \(r\) and all of
its derivatives vanish faster than every power of \(t\).
\end{proof}

\begin{prop}[Closed-set parameterized flat division]
\label{prop:closed-set-division}
Let \(C\subset\R\) be closed, let \(V\) be finite-dimensional, and let
\[
F\in C^\infty(\R_x\times\R^r_z;V).
\]
Suppose
\[
\partial_x^p\partial_z^\beta F(c,z)=0
\]
for every \(c\in C\), \(z\in\R^r\), \(p\geq0\), and parameter multi-index
\(\beta\).  Then there is \(\rho\in C^\infty(\R)\) such that
\[
\rho\geq0,\qquad Z(\rho)=C,
\]
\(\rho\) is flat on \(C\), and \(F/\rho\) off \(C\) extends by zero to a
jointly smooth function flat in the base variable along \(C\).
\end{prop}

\begin{proof}
If \(C=\varnothing\), take \(\rho=1\).  If \(C=\R\), the hypothesis gives
\(F=0\), so take \(\rho=0\) and the zero quotient.  Assume henceforth
that \(C\) is nonempty and proper.

Put \(U=\R\setminus C\) and \(d(x)=\dist(x,C)\).  On each bounded component
\((a,b)\) of \(U\), set
\[
\delta(x)=\frac{(x-a)(b-x)}{b-a};
\]
on a half-line component, use the distance to its finite endpoint.
Uniformly over all components,
\begin{equation}
\frac12d(x)\leq\delta(x)\leq d(x),
\qquad
|\delta^{(k)}(x)|\leq C_kd(x)^{1-k}.
\label{eq:regularized-distance-line}
\end{equation}
For bounded components this follows from
\[
|\delta'|\leq1,\qquad
\delta''=-\frac2{b-a},\qquad d(x)\leq\frac{b-a}{2},
\]
and the vanishing of all derivatives of order at least three; half-line
components are immediate.  Thus the constants do not deteriorate on
arbitrarily short complementary intervals.

Let \(K_j=\{z:|z|\leq j\}\).  For \(p,\beta,N,j\) and small \(t>0\),
define
\begin{equation}
A_{p,\beta,N,j}(t)=
\sup_{\substack{x\in U,\ |x|\leq j,\ z\in K_j\\\delta(x)\leq t}}
d(x)^{-N}
\left\|\partial_x^p\partial_z^\beta F(x,z)\right\|.
\label{eq:closed-profiles}
\end{equation}
Here and below, the supremum of an empty set is zero.
For \(t\leq1\), the distance comparison places a nearest point
\(c_x\in C\) in \([-j-2,j+2]\). For
\(G=\partial_x^p\partial_z^\beta F\), Taylor's formula at
\(c_x\) gives the following compact-uniform bound for every \(M\):
\[
\|G(x,z)\|\leq C_{M,p,\beta,j}d(x)^M.
\]
Since \(\delta(x)\leq t\) implies \(d(x)\leq2t\), taking the Taylor
order at least as large as the weight exponent gives
\[
A_{p,\beta,N,j}(t)
\leq C_{M,p,\beta,N,j}(2t)^{M-N}.
\]
Thus the profiles are finite and vanish faster than every power of \(t\).

Apply Lemma~\ref{lem:slow-denominator} simultaneously to the countable
family \eqref{eq:closed-profiles}, and extend the resulting \(r\) smoothly
and positively beyond the unit interval.  Define
\begin{equation}
\rho(x)=
\begin{cases}
r(\delta(x)),&x\in U,\\
0,&x\in C.
\end{cases}
\label{eq:closed-rho}
\end{equation}
Faà di Bruno's formula, the flatness of the denominator at zero, and
\eqref{eq:regularized-distance-line} show that every derivative of \(\rho\)
is \(O(d(x)^N)\) for every \(N\).  Thus \(\rho\) is smooth and flat along
its zero set, which is exactly \(C\).

On each compact base interval, wherever \(0<\rho\leq1\), Faà di Bruno
also gives
\begin{equation}
\left|\partial_x^q(\rho^{-1})\right|
\leq C_{q,J}\rho^{-(q+1)},
\label{eq:reciprocal-rho}
\end{equation}
where \(J\) denotes that interval.
Leibniz's formula, \eqref{eq:slow-denominator},
\eqref{eq:closed-profiles}, and \eqref{eq:reciprocal-rho} imply that every
mixed derivative of \(F/\rho\) is \(O(d(x)^N)\) for every \(N\), uniformly
on compact parameter sets.  Extend all these derivatives by zero and
induct on the base derivative order. At every \(c\in C\) we have
\(d(c+h,C)\leq |h|\), so the estimate with \(N=2\) makes the base
difference quotients tend to zero. Parameter derivatives vanish there
because the extensions are zero on the whole parameter slice.
This proves joint smoothness and flatness.
\end{proof}

\begin{cor}\label{cor:principal-test}
Let \(A=C^\infty(\R)\) and \(P=C^\infty(\R^{1+r})\).  For every \(a\in A\),
\begin{equation}
\ker(a:P\to P)=\operatorname{Ann}_A(a)P.
\label{eq:principal-kernel}
\end{equation}
Consequently, the natural map
\[
(a)\otimes_AP\longrightarrow P
\]
is injective.
\end{cor}

\begin{proof}
If \(aB=0\), let
\[
W=\operatorname{int}Z(a),
\qquad
C=\R\setminus W=\overline{\{a\neq0\}}.
\]
By continuity, every mixed derivative of \(B\) vanishes on \(C\), so
Proposition~\ref{prop:closed-set-division} gives \(B=\rho H\) with
\(Z(\rho)=C\).  The function \(a\) vanishes on \(W\), while \(\rho\)
vanishes on \(C\), so \(a\rho=0\).  This proves the forward inclusion in
\eqref{eq:principal-kernel}; the reverse inclusion is immediate.  Finally,
\[
(a)\otimes_AP\cong P/\operatorname{Ann}_A(a)P,
\]
and by \eqref{eq:principal-kernel} the map induced by multiplication by
\(a\) is injective on this quotient.
\end{proof}

For the higher-dimensional extension, we include the precise
regularized-distance construction needed below; compare
\cite{Stein1970} for the classical background.

\begin{lem}[Regularized distance]\label{lem:regularized-distance}
Let \(C\subset\R^m\) be nonempty, proper, and closed, with \(m\geq1\),
and write \(d(x)=\dist(x,C)\). There is a positive smooth function
\(\delta\) on \(\R^m\setminus C\) and positive constants \(c_0,c_1,C_\alpha\)
such that
\[
c_0d(x)\leq\delta(x)\leq c_1d(x),
\qquad
|D^\alpha\delta(x)|
\leq C_\alpha d(x)^{1-|\alpha|}
\]
for every multi-index \(\alpha\).
\end{lem}

\begin{proof}
Choose a nonnegative \(\vartheta\in C_c^\infty(B(0,1))\) of integral
one, and for \(\varepsilon>0\) put
\(\vartheta_\varepsilon(x)=\varepsilon^{-m}\vartheta(x/\varepsilon)\).
For \(s>0\) set
\[
\chi_s=\mathbf1_{\{s/2<d<4s\}}*\vartheta_{s/8}.
\]
The indicator is bounded, so convolution with the compactly supported
kernel is smooth and
\[
0\leq\chi_s\leq1,\qquad
|D^\alpha\chi_s|\leq
\|D^\alpha\vartheta_{s/8}\|_{L^1}\leq C_\alpha s^{-|\alpha|}.
\]
The function \(d\) is \(1\)-Lipschitz. Hence \(\chi_s=1\) wherever
\(s\leq d\leq2s\), and
\[
\supp\chi_s\subset\{3s/8\leq d\leq33s/8\}.
\]
On \(\R^m\setminus C\) define
\[
\delta=\sum_{k\in\mathbb Z}2^k\chi_{2^k}.
\]
This sum is locally finite. At a fixed point, only a bounded number
of dyadic scales can meet the support condition, and each is
comparable to \(d(x)\). Choosing \(s=2^k\) with \(s\leq d(x)<2s\)
gives \(\delta(x)\geq s\geq d(x)/2\); bounded overlap gives the upper
bound. Differentiating the locally finite sum and using the same
support comparison gives
\(|D^\alpha\delta(x)|\leq C'_\alpha d(x)^{1-|\alpha|}\).
\end{proof}

Using base multi-indices and the regularized distance of
Lemma~\ref{lem:regularized-distance}, the same proof gives parameterized
flat division along every nonempty proper closed subset of \(\R^m\). As
before, the empty set uses \(\rho=1\), and for \(C=\R^m\) the input is
zero, so one takes \(\rho=0\) and the zero quotient.
The corollary's argument then shows that if
\[
A_m=C^\infty(\R^m),\qquad P_{m,r}=C^\infty(\R^{m+r}),
\]
then
\[
\ker(a:P_{m,r}\to P_{m,r})
=\operatorname{Ann}_{A_m}(a)P_{m,r}
\]
for every \(a\in A_m\).  This all-dimensional principal-ideal statement
agrees with Steffens
\cite[Lemma~4.0.27, pp.~161--162]{Steffens2023}.
Ordinary algebraic flatness requires the corresponding injectivity
statement for every finitely generated ideal.

The division theorem also applies to a finite family of functions on
\(U\times V\) that are flat along \(\{0\}\times V\), where
\(U\subset\R^m\) and \(V\subset\R^r\) are neighborhoods of zero.
Choose compactly supported cutoffs in \(U\) and \(V\), equal to one on
smaller neighborhoods \(U_0\) and \(V_0\). Multiplying the family by
these cutoffs and extending by zero gives global input for the theorem
with \(C=\{0\}\). Restriction gives the original family a common base-only
divisor and jointly smooth flat quotients on the single product
\(U_0\times V_0\). Omitting the parameter variables gives the corresponding
statement for finite families of flat base germs.

\section{Tensor products and geometric applications}
\label{sec:dga-applications}

\subsection{Other notions of flatness}

Comparisons of the preceding results with other flatness theorems must
distinguish a change of coefficient ring from a change of tensor
product.  Malgrange's faithful flatness theorem for
\[
\OO_n\longrightarrow\E_n
\]
relates analytic and smooth germ rings in the same variables
\cite[Chapter~VI, Corollary~1.12]{Malgrange1966}.  In contrast, the maps
in Theorem~\ref{thm:global-germ-flatness} adjoin smooth variables to a
smooth coefficient ring.  Corollary~\ref{cor:submersion-nonflat}
establishes their ordinary nonflatness for germs and sheaves when the
target dimension is at least three and the fiber dimension is positive.

Likewise, the standard nuclear-space tensor-product identity gives a
topological isomorphism
\begin{equation}
C^\infty(\R^{m+r})
\cong
C^\infty(\R^m)\widehat\otimes_\pi C^\infty(\R^r)
\label{eq:kernel-theorem}
\end{equation}
of nuclear Fr\'echet spaces \cite[\S51]{Treves1967}; see also
\cite{Grothendieck1955}.  This completed tensor product and the ordinary
algebraic tensor product have different exactness properties:
\eqref{eq:kernel-theorem} holds in the same dimensions in which
Theorem~\ref{thm:main} gives a nonflat algebraic module.

Finally, the intrinsic coproduct \(\odot\) of near-point determined
\(C^\infty\)-rings provides a third tensor-product setting
\cite[\S4.54, p.~1076]{CarchediRoytenberg2013}.  Flatness in this setting
is defined using \(\odot\) rather than the algebraic tensor product.  The
corresponding definition and conjecture appear in
\cite[Definition~4.55, p.~1076 and Conjecture~4.59,
p.~1078]{CarchediRoytenberg2013}.

\subsection{Geometric dga equivalences}

Block's quasi-representability theorem illustrates one use of ordinary
flatness in passing from a model of the underlying complex to an object
over the dga. In its flatness-based alternative~(2), the underlying graded algebra
\(A^\bullet\) is flat as a left module over \(A^0\), and the underlying
complex of right \(A^0\)-modules has a bounded finite-projective model
with a specified quasi-isomorphism
\cite[arXiv~v2, Theorem~3.2.7(2), p.~12]{Block2010}.
The quasi-finite alternative~(1) does not impose this
graded-algebra flatness assumption. In alternative~(2), let
\(e^0:E^\bullet\to X^\bullet\) denote the quasi-isomorphism from that model
to the underlying complex of right \(A^0\)-modules.
In the proof, graded-algebra flatness ensures that
\[
\operatorname{Cone}(e^0)\otimes_{A^0}A^q
\]
remains acyclic in each relevant form degree. For the specified model
map, acyclicity of these tensor products is all that this step needs.

In the Dolbeault application on a compact complex manifold, Block
separately uses the sheaf-level flatness of smooth complex-valued
functions over \(\mathcal O_X\)
\cite[arXiv~v2, Lemma~4.1.6, p.~19]{Block2010}.
The scalar extensions in this application
therefore use analytic-to-smooth flatness and graded-algebra flatness,
rather than ordinary flatness of a smooth projection.
For a geometric construction involving a nonflat sheaf map, the derived
tensor product gives the corresponding scalar-extension functor.
Using this functor with compatible \(K\)-flat models raises questions of
perfectness, local integrability, and descent.  In a nonelliptic setting,
such as a tangential CR complex, the full dga also retains the higher
local cohomology of the complex.

\section{Formal quotients and flat residual relations}
\label{sec:formal-residual}

Throughout this section let \(d,r\geq1\) be finite, and write
\[
R=\E_d,\qquad S=\E_{d+r},\qquad
\mathcal F=\{f\in R:T_0f=0\},\qquad
A=R/\mathcal F=\R[[x_1,\ldots,x_d]].
\]
Here \(T=T_0:R\to A\) is the Taylor homomorphism, and
\(\mathfrak m=(x_1,\ldots,x_d)\subset A\).
The variables \(x\) are base variables and \(y\in\R^r\) are fiber
variables.  The scalar common-flat-divisor lemma already appears in
Tougeron--Merrien \cite[p.~183]{TougeronMerrien1970} and Nagel
\cite[Theorem~1]{Nagel1973}.  We use its base-only parameterized version,
proved in Section~\ref{sec:flat-division}.  Flatness and tensor
products below are meant in the ordinary algebraic sense.

In every finite base dimension, the quotient by the extended base-flat
ideal is faithfully flat over the formal base ring. Formal lifting
expresses each exact joint relation in finitely many exact base columns,
up to an exact, jointly base-flat remainder. The module used here is the
Taylor image of the smooth syzygies; in base dimension two it is free of
rank at most the row length. All coefficients share one fiber neighborhood.

\subsection{The uniform formal quotient}

\begin{lem}[The base-flat ideal]\label{lem:base-flat-ideal}
The ideal \(\mathcal F\) is flat and idempotent.  The multiplication map
\(\mathcal F\otimes_RS\to S\) is injective, and
\[
\Tor_i^R(A,S)=0\qquad(i>0).
\]
The inclusion \(\mathcal F\hookrightarrow R\) is not pure.
\end{lem}

\begin{proof}
Any finite collection of flat germs has a common divisor
\(\rho\in\mathcal F\), positive off zero, with flat quotients.
Thus \(\mathcal F\) is the filtered union of its principal ideals
\((\rho)\) of this kind. Each is free of rank one because \(\rho\)
is regular and remains so after pullback to \(S\).
Filtered colimits therefore prove flatness and injectivity of the
multiplication map.  For a single flat germ, the divisor and its
quotient are both flat, so \(\mathcal F^2=\mathcal F\).
The flat resolution
\[
0\longrightarrow\mathcal F\longrightarrow R\longrightarrow A
\longrightarrow0
\]
and this injectivity give the Tor vanishing.

For nonpurity, choose \(f\in\mathcal F\) positive off zero.  Then
\(f\in(f)\cap\mathcal F\), but \(f\notin f\mathcal F\):
an equality \(f=f\alpha\) with \(\alpha\in\mathcal F\) would force
\(\alpha=1\) by regular cancellation.
\end{proof}

\begin{lem}[Formal series with arbitrary vector-space coefficients]
\label{lem:formal-series-flat}
Let \(k\) be a field, \(W\) any \(k\)-vector space, and
\(A_k=k[[x_1,\ldots,x_d]]\), with \(d\) finite.  Then
\(W[[x_1,\ldots,x_d]]\) is a flat \(A_k\)-module.
\end{lem}

\begin{proof}
Choose a Hamel basis of the coefficient space, indexed by \(\Lambda\). With
\(\mathfrak m=(x_1,\ldots,x_d)\), coefficientwise expansion identifies
the module with
\[
D_\Lambda(A_k)=
\left\{(g_\lambda)\in A_k^\Lambda:
 \forall n,\ 
 \#\{\lambda:g_\lambda\notin\mathfrak m^n\}<\infty\right\}.
\]
Indeed, each coefficient has finite Hamel support, and there are only
finitely many monomials below a fixed total degree.
Equivalently, this is the \(\mathfrak m\)-adic completion of the
arbitrary-rank free module \(\bigoplus_{\lambda\in\Lambda}A_k\).
Its flatness is the standard adically free module theorem
\cite[Corollary~2.9 and Theorem~3.4]{Yekutieli2011}; see also
\cite[Tag~06LE]{StacksProject}.  We give a direct proof, using finite
generation and Artin--Rees over the formal power-series ring.

For a finite row \(f\in A_k^q\), its formal kernel \(K\) is finitely
generated; fix generators \(c_1,\ldots,c_s\).  Artin--Rees gives
an integer \(c\geq0\) such that
\begin{equation}
K\cap\mathfrak m^{n+c}A_k^q\subset\mathfrak m^nK
\qquad(n\geq0).
\label{eq:formal-ar-loss}
\end{equation}
A relation of the given row in \(D_\Lambda(A_k)^q\) is a decaying family
\(B_\lambda\in K\). If a member has minimum coordinate order
\(\nu_\lambda<\infty\), write
\[
B_\lambda=\sum_{j=1}^s c_jH_{j\lambda},
\qquad
H_{j\lambda}\in
\mathfrak m^{\max(0,\nu_\lambda-c)}.
\]
Equation~\eqref{eq:formal-ar-loss} permits such coefficients; use zero
coefficients for zero vectors.  The families
\((H_{j\lambda})_\lambda\) therefore still decay \(\mathfrak m\)-adically,
so they belong to \(D_\Lambda(A_k)\) and give a finite
factorization of the original relation.  The equational criterion
proves flatness.  Noetherianity enters only through the formal
power-series ring.
\end{proof}

\begin{prop}[The uniform formal quotient]
\label{prop:uniform-formal-quotient}
There is a natural isomorphism
\begin{equation}
S/\mathcal FS\cong
\varinjlim_{V\ni0}C^\infty(V)[[x_1,\ldots,x_d]],
\label{eq:uniform-formal-quotient}
\end{equation}
where the transition maps restrict every coefficient to the same
smaller fiber neighborhood.  This is a faithfully flat \(A\)-algebra.
\end{prop}

\begin{proof}
The map takes a representative \(H\) on \(U\times V\) to its base
Taylor coefficient functions
\[
\mathcal T(H)=
\sum_\alpha\frac{\partial_x^\alpha H(0,y)}{\alpha!}x^\alpha.
\]
Zero in the colimit means that all these functions vanish on one
smaller \(V'\), so all their fiber derivatives vanish there too.
Parameterized scalar flat division gives \(H=\rho G\), with
\(\rho\in\mathcal F\), so \(H\in\mathcal FS\).  Conversely, a finite
sum of \(\mathcal F\)-multiples has every base Taylor coefficient
function zero on one common fiber neighborhood.  Thus the kernel is
exactly \(\mathcal FS\).

Parameterized Borel realization proves surjectivity.  Explicitly,
for coefficients \(h_\alpha\in C^\infty(V)\), sum the terms
\[
h_\alpha(y)x^\alpha\chi(\lambda_\alpha x),
\]
where \(\chi\) is compactly supported and equal to one near zero.
For \(n=|\alpha|\), every base derivative of order
less than \(n\) has norm bounded by a constant times
\(\lambda_\alpha^{|\beta|-n}\).  Choose \(\lambda_\alpha\) so that the
term's mixed seminorms of total order at most \(n-1\), on the first
\(n-1\) compact sets of a parameter exhaustion, are at most \(2^{-n}\).
For each fixed seminorm, only finitely many low-degree terms are
excluded. There are polynomially many multiindices of degree \(n\), so
the series converges in every mixed seminorm and has the prescribed jets.
The parameterized Borel theorem in
\cite[Theorem~15.4, pp.~160--161]{KrieglMichor1997} also gives such a
realization, but assumes that each coefficient map has bounded
derivatives.  A fixed locally finite precompact cover \(V_i\) of \(V\),
with a subordinate partition of unity \(\theta_i\in C_c^\infty(V_i)\),
reduces arbitrary smooth coefficients to this case.  Apply the theorem
with scalar target to each family \(\theta_i h_\alpha\) on \(V\), and
multiply its realization by \(\eta_i\in C_c^\infty(V_i)\), equal to one
near \(\supp\theta_i\).  The resulting sum is locally finite on
\(\R^d\times V\), and the Taylor coefficients of its summands add up to
\(h_\alpha\).  This gives the common-\(V\) statement in the usual smooth
seminorms on \(C^\infty(V)\).

Lemma~\ref{lem:formal-series-flat}, with \(W=C^\infty(V)\), and
filtered colimits prove flatness.  Evaluation at \(y=0\), followed
by reduction modulo \(\mathcal F\), gives an \(A\)-linear retraction
of \(A\to S/\mathcal FS\).  Thus \(A\) is a direct summand of this
flat module, proving faithfulness.
\end{proof}

\begin{cor}[Tor on formal coefficient modules]
\label{cor:formal-coefficient-tor}
For every \(R\)-module \(M\) with \(\mathcal FM=0\),
\[
\Tor_i^R(M,S)=0\qquad(i>0).
\]
\end{cor}

\begin{proof}
Lemma~\ref{lem:base-flat-ideal} and change of rings give
\[
\Tor_i^R(M,S)\cong\Tor_i^A(M,S/\mathcal FS),
\]
which vanishes by Proposition~\ref{prop:uniform-formal-quotient}.
The comparison comes from the double complex
\(P_\bullet\otimes_R Q_\bullet\), where \(P_\bullet\) is an
\(A\)-free resolution of \(M\) and \(Q_\bullet\) is an \(R\)-free
resolution of \(S\).  Its two filtrations use, respectively,
\(\Tor_{>0}^R(A,S)=0\) and the \(A\)-freeness of
\(A\otimes_R Q_j\).
\end{proof}

\begin{rem}[Coefficient germs]
\label{rem:nonuniform-taylor}
The ring \(\E_r[[x]]\) tests equality one coefficient germ at a time,
not on a common fiber neighborhood as in
\eqref{eq:uniform-formal-quotient}.  Choose
\(\phi\in C_c^\infty((-1/10,1/10))\) with \(\phi(0)=1\), and put
\[
G(x,y)=\sum_{n\geq4}2^{-n^3}
\phi\!\left(\frac{y_1-2^{-n}}{2^{-4n}}\right)x_1^n.
\]
On a fixed small product, the superquadratic exponent dominates
every mixed derivative loss, so \(G\) is smooth.  Each base Taylor
coefficient is the zero fiber germ, but no single fiber
neighborhood makes all coefficient functions zero: the
\(n\)-th coefficient is nonzero at \(y_1=2^{-n}\).
Thus \(G\notin\mathcal FS\), although its image in the ring of
series with fiber-germ coefficients is zero.
\end{rem}

\subsection{Formal removal and the planar column bound}

\begin{lem}[Formal lifting with smooth parameters]
\label{lem:formal-parameter-lift}
Let \(M\subset A^q\), and choose a finite generating matrix
\(C:A^s\to M\).  If
\(\widehat B\in C^\infty(V)[[x]]^q\) satisfies
\(\widehat B(\,\cdot\,,y)\in M\) for every \(y\in V\), there is
\(\widehat H\in C^\infty(V)[[x]]^s\) on that same \(V\) with
\(C\widehat H=\widehat B\).
\end{lem}

\begin{proof}
Apply Artin--Rees to \(M\subset A^q\), with loss \(c\) as in
\eqref{eq:formal-ar-loss}.  Let \(E_n\) be the real vector space
of degree-\(n\) terms of elements of \(M\cap\mathfrak m^nA^q\).
Choose a real basis \(p_{n,\ell}\) of this space, lifts \(e_{n,\ell}\) in
that intersection, and preimages
\[
Ch_{n,\ell}=e_{n,\ell},\qquad
h_{n,\ell}\in\mathfrak m^{\max(0,n-c)}A^s.
\]
Artin--Rees permits these choices for \(n\geq c\); choose arbitrary
preimages in the finitely many earlier degrees.

At each stage subtract the terms already matched,
\(\sum_{j<n,\ell}e_{j,\ell}b_{j,\ell}(y)\), from the given series.
The residual remains pointwise in \(M\) and vanishes in degrees
below \(n\), so its degree-\(n\) term lies in the fixed
finite-dimensional space \(E_n\).  Coordinate extraction in the
basis \(p_{n,\ell}\) gives smooth functions \(b_{n,\ell}\) on
the same \(V\).  The induction matches all coefficients.

Set \(\widehat H=\sum_{n,\ell}h_{n,\ell}b_{n,\ell}(y)\).
A coefficient of degree \(k\) receives contributions only from
\(n\leq k+c\), with finitely many \(\ell\) for each \(n\).
It is therefore a finite sum of smooth functions on \(V\), and the
choice of preimages and the induction give \(C\widehat H=\widehat B\)
coefficientwise.
\end{proof}

\begin{thm}[Exact formal removal in every dimension]
\label{thm:exact-formal-removal}
Let \(a\in R^q\), \(K=\ker(a:R^q\to R)\), and \(M=T(K)\subset A^q\).
Choose a minimal formal generating list of \(M\) and exact smooth
lifts \(c_1,\ldots,c_s\in K\).  Every exact joint relation has a
decomposition on one product neighborhood
\begin{equation}
B=\sum_{j=1}^s c_jH_j^0+B_0,\qquad
aB_0=0,\qquad B_0\text{ jointly base-flat}.
\label{eq:exact-formal-removal}
\end{equation}
Here \(s=\mu_A(M)\) is finite, but is not uniformly bounded by the
row length in higher dimensions.
\end{thm}

\begin{proof}
Borel realization of formal scalar multipliers makes \(M=T(K)\)
an \(A\)-submodule, hence a finitely generated one.  Its chosen
generators have exact base lifts by the definition of the actual
Taylor image, and the finitely many lifts are exact on one common base
neighborhood.

For each \(y\), the slice \(B(\,\cdot\,,y)\) is an exact base
syzygy germ, so its Taylor series lies in the actual Taylor image.
Apply Lemma~\ref{lem:formal-parameter-lift} to the base Taylor coefficients
as functions of the fiber variable. Parameterized Borel realization
of the formal multipliers gives the \(H_j^0\). The remainder is still
an exact relation. Its base Taylor coefficients vanish as functions on
the same fiber neighborhood, so all its mixed derivatives vanish
along the zero base slice.
The same argument covers empty formal generating lists and zero rows.
\end{proof}

\begin{lem}[The planar formal bound]\label{lem:planar-taylor-free}
For \(d=2\), the actual Taylor image \(M=T(K)\) is finite free.
In particular \(s\leq q\) in
Theorem~\ref{thm:exact-formal-removal}.
\end{lem}

\begin{proof}
Suppose \(x_1\widehat c,x_2\widehat c\in M\), and lift them to exact
relations \(k,\ell\in K\).  The exact vector \(x_2k-x_1\ell\) is flat, so
\[
x_2k-x_1\ell=(x_1^2+x_2^2)v
\]
with \(v\) smooth-flat. Cancelling the regular scalar in the row
equation shows that the quotient is still an exact relation.
Set \(k'=k-x_2v\), \(\ell'=\ell+x_1v\); these are still exact lifts.
Then \(x_2k'=x_1\ell'\).  On \(x_1=0\), this implies \(k'=0\),
including the origin by continuity.  Hadamard division gives
\(k'=x_1c\); cancellation gives \(\ell'=x_2c\), with
\(c\in K\) and \(T(c)=\widehat c\).
Thus \((M:\mathfrak m)=M\).

For \(Q=A^q/M\ne0\), this says that its socle is zero, so its
depth is at least one.  The depth lemma gives
\(\operatorname{depth}M\geq2\).  Since \(A\) is a regular local
ring of dimension two, Auslander--Buchsbaum makes \(M\) projective,
hence free.  The cases \(M=0\) and \(Q=0\) are immediate.
\end{proof}

The Taylor image \(T(K)\) need not be the full kernel of \(T(a)\).
Finite generation of the image suffices for removal; in the plane,
freeness gives the column bound.

\subsection{Low-dimensional projections}

Parameterized division gives the principal-ideal injectivity test, and
formal removal reduces an exact joint relation to the jointly base-flat
residual \(B_0\) in \eqref{eq:exact-formal-removal}. These statements
alone do not give finite factorization of arbitrary such residuals.
The planar example in \cite{ZengPlanar2026} shows that such a finite
factorization can fail globally, for point germs, and for the
common-base extension retaining the whole real fiber.
No one-dimensional projection-flatness theorem is claimed here.

At each fixed base dimension, Theorem~\ref{thm:global-germ-flatness}
shows that global and germ projection flatness are equivalent and that
the answer does not depend on the finite positive fiber dimension.
These comparisons alone do not decide flatness in either low dimension.

\appendix

\section{Closed {\L}ojasiewicz ideals and tensor injectivity}\label{app:loj}

The ideal
\[
I=(a_1,a_2,a_3,a_4)\subset C^\infty(\R^3)
\]
from Section~\ref{sec:global-row} is closed and satisfies compactwise {\L}ojasiewicz
inequalities.  We establish these properties and compare them with
algebraic tensor injectivity.

Put
\[
Z=Z(I),\qquad
\Sigma(x)=\sum_{i=1}^4a_i(x)^2.
\]
Let \(\mathfrak m_Z^\infty\) denote the ideal of smooth functions whose
derivatives of all orders vanish on \(Z\).

\begin{prop}\label{prop:zero-set}
The common zero set of \(I\) is
\[
Z=\{p_N:N\geq2\}.
\]
\end{prop}

\begin{proof}
Outside the supports of the \(\eta_N\), one has \(a_1=1\).  A point in
their union belongs to the support of a unique \(\eta_N\), and there
\[
a_1=1-\eta_N+\eta_NX_N^N,\qquad
a_2=\eta_NY_N^N,\qquad
a_3=\eta_NZ_N^N,\qquad
a_4=\eta_NL_N^N.
\]
If all four functions vanish, then \(\eta_N>0\), since otherwise
\(a_1=1\).  The last three equations then give
\[
Y_N=Z_N=L_N=0,
\]
and hence \(X_N=0\).  Thus the point is \(p_N\); conversely,
\(\eta_N=1\) there, so all four functions vanish.
\end{proof}

\begin{prop}\label{prop:compact-lojasiewicz}
For every compact set \(K\subset\R^3\), there are constants
\(C_K>0\) and \(\alpha_K>0\) such that
\begin{equation}
\Sigma(x)\geq C_K\,\dist(x,Z)^{\alpha_K}
\qquad(x\in K).
\label{eq:compact-lojasiewicz}
\end{equation}
There is no single finite exponent that works near all points of \(Z\).
\end{prop}

\begin{proof}
The claim is vacuous for the empty set. If \(K\cap Z=\varnothing\),
compactness gives a positive minimum of \(\Sigma\) and a finite
maximum of \(\dist(\mathord\cdot,Z)\), so any positive exponent works.
Otherwise the set \(\mathcal N_K=\{N:p_N\in K\}\) is finite and nonempty.
For \(N\in\mathcal N_K\), choose disjoint open neighborhoods
\(U_N\subset B(p_N,2)\) of radius at most one.
With \(N_{\max}=\max\mathcal N_K\), set
\(\alpha_K=2N_{\max}\).  On \(U_N\),
\[
\Sigma\geq X_N^{2N}+Y_N^{2N}+Z_N^{2N}
\geq3^{1-N}
 (X_N^2+Y_N^2+Z_N^2)^N.
\]
The separation of the points \(p_N\) gives
\[
\dist(x,Z)^2=X_N^2+Y_N^2+Z_N^2
\]
on \(U_N\).  Since the radius is at most one and \(N\leq N_{\max}\),
these two relations bound \(\Sigma\) below by a positive constant
times \(\dist(x,Z)^{2N_{\max}}\).

The compact remainder
\[
K\setminus\bigcup_NU_N
\]
is disjoint from \(Z\). If it is nonempty, \(\Sigma\) has a positive minimum and
\(\dist(x,Z)\) a finite maximum on it; these supply the remaining
constant in \eqref{eq:compact-lojasiewicz}. If it is empty, the local
estimates already cover \(K\).

For the final assertion, take
\((X_N,Y_N,Z_N)=(t,0,0)\) in the polynomial region.  Then
\[
\Sigma=2t^{2N},\qquad \dist(x,Z)=|t|.
\]
Given a fixed exponent \(\alpha\), choose \(2N>\alpha\) and let
\(t\to0\).  The ratio
\(\Sigma/\dist(\mathord\cdot,Z)^\alpha\) tends to zero.
\end{proof}

\begin{lem}\label{lem:flat-division}
Let \(h\in C^\infty(\R^3)\) be flat at the origin.  For every \(N\geq1\)
there are smooth functions \(u_1,u_2,u_3\), flat at the origin, such that
\[
h=x^Nu_1+y^Nu_2+z^Nu_3.
\]
\end{lem}

\begin{proof}
Away from the origin, set
\[
D=x^{2N}+y^{2N}+z^{2N},
\qquad
u_1=\frac{x^Nh}{D},\quad
u_2=\frac{y^Nh}{D},\quad
u_3=\frac{z^Nh}{D}.
\]
The positive homogeneous polynomial \(D\) is comparable to
\((x^2+y^2+z^2)^N\), and
\[
\partial^\beta(D^{-1})
=O\bigl(\lVert(x,y,z)\rVert^{-2N-|\beta|}\bigr).
\]
Since every derivative of \(h\) vanishes to infinite order at the origin,
Leibniz's rule shows that every derivative of each \(u_i\) tends to zero
there.  Extended by zero, the \(u_i\) are smooth and flat at the origin,
and the displayed identity holds.
\end{proof}

\begin{prop}\label{prop:flat-ideal-contained}
One has
\[
\mathfrak m_Z^\infty\subset I.
\]
\end{prop}

\begin{proof}
Let \(h\in\mathfrak m_Z^\infty\).  Choose smooth functions \(\rho_N\)
with pairwise disjoint supports such that
\[
\rho_N=1\text{ near }p_N,
\qquad
\supp\rho_N\Subset B(p_N,2).
\]
The sums below are locally finite.  Applying
Lemma~\ref{lem:flat-division} in the translated coordinates gives
compactly supported smooth functions \(u_{N,1},u_{N,2},u_{N,3}\) such
that
\[
\rho_Nh=
X_N^Nu_{N,1}+Y_N^Nu_{N,2}+Z_N^Nu_{N,3}.
\]
Explicitly, away from \(p_N\),
\[
u_{N,1}=\frac{X_N^N\rho_Nh}{X_N^{2N}+Y_N^{2N}+Z_N^{2N}},
\]
and analogously for \(Y_N,Z_N\); all three are extended by zero
at \(p_N\). In particular, \(\supp u_{N,i}\subset\supp\rho_N\), and on
this support the global row is the polynomial row, so
\begin{equation}
\sum_N\rho_Nh
=a_1U_1+a_2U_2+a_3U_3,
\qquad
U_i=\sum_Nu_{N,i}.
\label{eq:local-flat-patching}
\end{equation}

The residual function
\[
h_0=h\left(1-\sum_N\rho_N\right)
\]
vanishes on a neighborhood of \(Z\).  On \(\R^3\setminus Z\), define
\[
v_i=\frac{h_0a_i}{\Sigma},
\qquad i=1,\ldots,4,
\]
and set \(v_i=0\) near \(Z\).  These definitions glue smoothly because
\(h_0\) already vanishes on such a neighborhood.  The resulting functions
satisfy
\[
h_0=\sum_{i=1}^4a_iv_i.
\]
Adding this identity to \eqref{eq:local-flat-patching} expresses \(h\)
as an element of \(I\).
\end{proof}

For each \(N\), let \(\E_{p_N}\) be the ring of smooth germs at \(p_N\)
and put
\[
J_N=(X_N^N,Y_N^N,Z_N^N,L_N^N)\subset\E_{p_N}.
\]

\begin{prop}\label{prop:local-membership}
The ideal \(I\) admits the characterization
\begin{equation}
I=
\{h\in C^\infty(\R^3):h_{p_N}\in J_N
  \text{ for every }N\}.
\label{eq:local-characterization}
\end{equation}
\end{prop}

\begin{proof}
The left-to-right inclusion is immediate.  Conversely, suppose
\(h_{p_N}\in J_N\) for every \(N\).  Choose disjoint neighborhoods
\[
V_N\Subset B(p_N,2)
\]
and local coefficients \(q_{N,i}\) such that
\[
h=\sum_{i=1}^4a_iq_{N,i}
\quad\text{on }V_N.
\]
Choose cutoffs \(\sigma_N\) supported in \(V_N\) and equal to one near
\(p_N\).  Extending \(\sigma_Nq_{N,i}\) by zero and summing over \(N\)
gives global smooth coefficients because the family is locally finite.
These coefficients represent \(\sum_N\sigma_Nh\).  The residual
\[
h\left(1-\sum_N\sigma_N\right)
\]
vanishes near \(Z\), and the quotients
\(h_0a_i/\Sigma\) from the proof of
Proposition~\ref{prop:flat-ideal-contained}, formed from this residual,
represent it.  Hence \(h\in I\).
\end{proof}

\begin{prop}\label{prop:closed-ideal}
The ideal \(I\) is closed in the standard Fr\'echet topology of
\(C^\infty(\R^3)\).
\end{prop}

\begin{proof}
The local ideal \(J_N\) contains
\[
(X_N^N,Y_N^N,Z_N^N)
\supset\mathfrak m_{p_N}^{\,3N-2}.
\]
Indeed, every monomial of total degree at least \(3N-2\) has some exponent
at least \(N\). Finite-order Hadamard division identifies
\(\mathfrak m_{p_N}^{\,3N-2}\) with the kernel of the
\((3N-3)\)-jet map. Membership of a germ in \(J_N\) therefore depends
only on its \((3N-3)\)-jet.  The set
\[
\{h\in C^\infty(\R^3):h_{p_N}\in J_N\}
\]
is the inverse image of a linear subspace of a finite-dimensional jet
space under a continuous jet-evaluation map, hence is closed.  By
\eqref{eq:local-characterization}, \(I\) is the intersection of these
closed sets over all \(N\), and is therefore closed.
\end{proof}

\begin{cor}\label{cor:lojasiewicz-ideal}
The ideal \(I\) contains \(\mathfrak m_Z^\infty\), satisfies the
compactwise inequality \eqref{eq:compact-lojasiewicz}, and is closed.
In particular, it is {\L}ojasiewicz under the two equivalent criteria
in \cite[Definition~4.0.22]{Steffens2023}.
\end{cor}

The tensor-injectivity assertion for {\L}ojasiewicz ideals in
\cite[p.~160]{Steffens2023}, formulated there for a map from \(\Tor_0\),
would give injectivity of
\begin{equation}
I\otimes_{C^\infty(\R^3)}C^\infty(\R^4)
\longrightarrow C^\infty(\R^4)
\label{eq:steffens-map}
\end{equation}
for the present ideal.  Corollary~\ref{cor:lojasiewicz-ideal} and the
nonzero kernel element \eqref{eq:tor-nonzero} give a counterexample to
this assertion for the ordinary global algebraic tensor product.
By contrast, the positive cases of
\cite[Lemma~4.0.27, pp.~161--162]{Steffens2023} concern principal ideals
and ideals \(\mathfrak m_X^\infty\).

Local orders grow along the noncompact zero set.
Proposition~\ref{prop:compact-lojasiewicz} shows why this is
compatible with compactwise {\L}ojasiewicz estimates: their exponents
need not be uniform.

Steffens asks whether the homotopy theory of simplicial \(C^\infty\)-rings
is determined by that of simplicial \(\R\)-algebras. He relates this
question to flatness of the family
\[
\bigl\{
C^\infty(\R^n)\otimes C^\infty(\R^m)
\longrightarrow C^\infty(\R^{n+m})
\bigr\}_{m,n\geq1},
\]
and expects a negative answer \cite[p.~160]{Steffens2023}.
Take \(A=C^\infty(\R^3)\) and \(D=C^\infty(\R)\). A real basis of \(D\)
makes \(A\otimes_\R D\) a free \(A\)-module. If its map to
\(C^\infty(\R^4)\) were flat, the composite over \(A\) would be flat,
contrary to Theorem~\ref{thm:main}. One counterexample thus suffices.
The external-tensor conditions in group~(1) of
\cite[Proposition~4.0.2, pp.~153--154]{Steffens2023} imply the
coordinate-projection conditions in group~(2); Theorem~\ref{thm:main}
rules out the universal assertion, as Steffens expected.

\section*{Acknowledgments}

The author thanks the participants in the MathOverflow discussions
\cite{MO1217,MO348380} for recording the question and clarifying
the different notions of flatness involved.

The author used AI-assisted tools to explore proofs, check sources,
and edit the exposition. All mathematical statements and proofs are
the author's responsibility.

\printbibliography

\end{document}